\documentclass{article}

\usepackage[a4paper,margin=30mm]{geometry}
\usepackage{amsmath,amssymb,amsthm,mathtools}

\usepackage{enumitem}
\usepackage{microtype}
\usepackage[hidelinks]{hyperref}
\usepackage{indentfirst}
\usepackage{xcolor}

\title{A Cumulative-Exposure Logarithm Law\\for Nonautonomous Dynamical Systems}
\author{ Stefano Galatolo\footnote{Dipartimento di Matematica, Università di Pisa. Email: \texttt{stefano.galatolo@unipi.it}.}
    \quad Antonio Marinucci\footnote{Dipartimento di Matematica, Università di Roma Tor Vergata. Email: \texttt{antonio.marinucci@mat.uniroma2.it}. }}

\date{\today}

\newtheorem{theorem}{Theorem}[section]
\newtheorem{proposition}[theorem]{Proposition}

\newtheorem{corollary}[theorem]{Corollary}
\newtheorem{remark}[theorem]{Remark}
\newtheorem{definition}[theorem]{Definition}
\newtheorem{assumption}[theorem]{Assumption}

\newcommand{\Lip}{\operatorname{Lip}}
\newcommand{\id}{\operatorname{id}}
\newcommand{\E}{\mathbb{E}}
\newcommand{\Var}{\operatorname{Var}}
\newcommand{\1}{\mathbf{1}}
\newcommand{\Bs}{\mathcal{B}_{s}}
\newcommand{\Bw}{\mathcal{B}_{w}}

\begin{document}
\begingroup
\renewcommand{\textasteriskcentered}{\ensuremath{\ast}}
\maketitle
\endgroup

\begin{abstract}
We study how the first hitting time of a ball scales as its radius
tends to zero in a nonautonomous sequential dynamical system.
Fix a target $y$ and sample the initial point from a probability
measure $\mu_0$. Let $\mu_n$ be its distribution after $n$ iterations.
The expected number of visits to $B_r(y)$ in the first $N$ iterations
is $\sum_{n=1}^N\mu_n(B_r(y))$. We call this sum the \emph{cumulative
exposure} and denote by $N_r(y)$ the first $N$ for which it reaches
or exceeds one.

Quantitative bounds on cumulative exposure before
and after $N_r(y)$, together with uniform superpolynomial decay of correlations for bounded Lipschitz
observables, yield the following analog
of classical logarithm laws for autonomous systems: for $\mu_0$-almost every $x$, the first hitting time $\tau_r(x,y)$
satisfies
\[
  \lim_{r\to0}\frac{\log\tau_r(x,y)}{\log N_r(y)}=1\ .
\]
In particular, if cumulative exposure scales as $r^dN^\beta$
up to arbitrarily small errors in the exponents, with $d>0$
and $0<\beta\leq1$, then
$\tau_r(x,y)=r^{-d/\beta+o(1)}$ almost surely as $r\to0$,
illustrating how time-dependent target accessibility can
alter the classical relation between hitting times and
local dimension.
Our approach also applies to systems with fractal attractors
and nonconvergent marginal distributions.
Among other examples, we apply our main result to a forced solenoidal map.
\end{abstract}



\section{Introduction}

How long does a typical orbit take to reach a small neighborhood of
a prescribed point? Let $T$ be a map on a metric space $(X,d)$,
fix a target $y\in X$, and denote by $\tau_r(x,y)$ the first time
$n\geq1$ for which $T^n(x)\in B_r(y)$. A logarithm law describes
the asymptotic growth of this waiting time as $r\to0$.
Equivalently, one may fix the observation time $N$ and ask how
closely the orbit has approached $y$. Writing
$d_N(x,y)=\min_{1\leq n\leq N}d(T^n(x),y)$, the two formulations
are related, for $0<h<\infty$, by
\[
 \lim_{r\to0}\frac{\log\tau_r(x,y)}{-\log r}=h
 \quad\Longleftrightarrow\quad
 \lim_{N\to\infty}\frac{-\log d_N(x,y)}{\log N}=\frac1h
\]
(see~\cite[Proposition~11]{GalatoloPeterlongo2010}).
In many measure-preserving systems, the exponent $h$ for a typical
initial point $x$ is the local dimension of the invariant measure at $y$.

Classical logarithm laws arose in geometry, Diophantine approximation,
and combinatorics. Sullivan's logarithm law relates the depth of cusp
excursions of a typical geodesic to the logarithm of the elapsed time,
with applications to Diophantine approximation~\cite{Sullivan1982}.
Kleinbock and Margulis established analogous excursion laws for flows
on homogeneous spaces~\cite{KleinbockMargulis1999}.
A combinatorial analog, established by Erd\H{o}s and
R\'enyi~\cite{ErdosRenyi1970} and subsequently refined by
Erd\H{o}s and R\'ev\'esz~\cite{ErdosRevesz1977}, concerns
the longest run of heads in $N$ tosses of a fair coin,
whose length is almost surely asymptotic to $\log_2 N$.


Taking $y=x$ leads to quantitative recurrence. The relation between
recurrence rates and local dimension was studied
in~\cite{Boshernitzan1993,BarreiraSaussol2001,Saussol2006}.
For a fixed target $y$, the lower and upper local dimensions of an
invariant probability measure $\mu$ give lower bounds for the
corresponding hitting-time exponents for $\mu$-almost every $x$,
without any mixing assumption~\cite{Galatolo2005}.
If correlations of Lipschitz observables decay superpolynomially
and the local dimension exists, the hitting-time exponent equals
that dimension~\cite{Galatolo2007}. More precisely,
\[
 \lim_{r\to0}\frac{\log\tau_r(x,y)}{-\log r}
 =d_\mu(y)=\lim_{r\to0}\frac{\log\mu(B_r(y))}{\log r}
 \qquad\text{for $\mu$-almost every $x$.}
\]
Thus one can recover the local dimension from the scaling of
typical waiting times and conversely.

The rate of mixing matters here. In smooth, slowly mixing systems,
typical hitting times may grow faster than every power of
$\frac{1}{r}$~\cite{GalatoloPeterlongo2010}. Even polynomial decay of
correlations can coexist with a lower hitting-time exponent strictly
larger than the local dimension, and similar results also hold for
quantitative recurrence~\cite{GalatoloRousseauSaussol2015}.


The probability of observing an extreme event within a given time
interval can be expressed in terms of the first hitting time of
the corresponding exceedance set~\cite{FreitasFreitasTodd2010,LucariniEtAl2016}.
In climate science, for example, close recurrences of North Atlantic
circulation patterns have been used to estimate local dimension, persistence and to investigate their relation to predictability
and weather extremes~\cite{FarandaMessoriYiou2017}. In this context, logarithm laws provide a way to relate
the frequency of rare events to the local geometry of
the underlying measure under relatively weak spatial
scaling assumptions. This is particularly useful for
systems with fractal attractors, where the lack of
regular variation of small-ball probabilities may
prevent the existence of classical extreme value laws
even when the local dimension is well defined~\cite{delAmoEtAl2025}.

In systems subject to time-dependent forcing, the probability of
visiting a given target may itself change over time.
H\"usler~\cite{Husler1986} studied extreme value laws for
nonstationary sequences, and Freitas, Freitas and
Vaienti~\cite{FreitasFreitasVaienti2017} established such laws
for classes of sequential and random dynamical systems.

In the direction of logarithm laws in the nonautonomous setting, \cite{GalatoloFaranda2025} showed that, under
suitable loss-of-memory assumptions, sufficiently rapid
convergence of the evolving distributions to an equilibrium
measure allows one to identify the hitting-time exponent
with its local dimension at the target.
These scaling relations were subsequently investigated
numerically in a nonautonomous H\'enon map and in
climate-model simulations under time-dependent
forcing~\cite{CharoEtAl2026}.

Logarithm laws are also closely related to dynamical
Borel--Cantelli properties. In the autonomous setting,
\cite{GalatoloKim2007} showed that suitable
dynamical Borel--Cantelli properties imply logarithm laws
for hitting times, and established partial converses.
More recently, in the nonautonomous setting, \cite{Bennett2026} proved a
quantitative dynamical Borel--Cantelli theorem for
nonautonomous systems preserving a common probability
measure and satisfying a uniform mixing condition.

 Although different in nature, these latter approaches share
a common feature. The statistical behavior of the system
is described in terms of a single reference measure,
either preserved throughout the evolution or approached
sufficiently rapidly as time tends to infinity.
From the perspective of applications, this is a substantial
restriction. In realistic models of physical phenomena
subject to time-dependent forcing, the statistical
distribution of the system may continue to evolve
indefinitely. Moreover, even when a limiting distribution
exists, its local dimension may fail to predict the
hitting-time exponent, as one of our examples illustrates. This leads to the following question:
\emph{When the probability of visiting $B_r(y)$ varies
from one iterate to the next, what determines the time
scale of the first visit?}

\smallskip
\noindent\textbf{Main results.}  We show that this time scale is determined by the expected number
of visits accumulated over time, yielding a reference scale that takes into account the entire evolution of the target probabilities. Given a sequence of maps
$(T_n)_{n\geq0}$ and an initial probability measure $\mu_0$, let
$\mu_n$ denote the distribution after $n$ iterations.
We define the \emph{cumulative exposure} to $B_r(y)$ and the
associated characteristic time by
\[
 A_N(r,y)=\sum_{n=1}^N\mu_n(B_r(y))\ ,\qquad
 N_r(y)=\inf\{N\geq1:A_N(r,y)\geq1\}\ .
\]

Crimmins and Saussol~\cite{CrimminsSaussol2022} used
cumulative target probabilities to rescale time in a
quenched Poisson limit for visits to shrinking cylinders
in random subshifts of finite type.
Here we use the corresponding level-one time to establish
an almost sure logarithm law for visits to metric balls.

Assume that correlations of bounded Lipschitz observables decay
superpolynomially, uniformly in the initial time.
Under the conditions of Definition~\ref{def:admissible-scale} on
the growth of exposure before and after $N_r(y)$,
Theorem~\ref{thm:cumulative-log-law} gives
\[
 \lim_{r\to0}\frac{\log\tau_r(x,y)}{\log N_r(y)}=1
 \qquad\text{for $\mu_0$-almost every $x$.}
\]
This comparison does not require $N_r(y)$ to have a scaling
exponent in $r$. In the autonomous case with invariant probability
$\mu$, we have $A_N(r,y)=N\mu(B_r(y))$, so that
$N_r(y)=\big\lceil\frac{1}{\mu(B_r(y))}\big\rceil$ whenever $\mu(B_r(y))>0$.
This recovers the classical connection with local dimension.

We then show how the assumptions on cumulative exposure
in Theorem~\ref{thm:cumulative-log-law} can be verified
in several concrete situations, using estimates on the
dependence of $A_N(r,y)$ on the radius $r$ and the
observation time $N$.
In particular, Theorem~\ref{thm:threshold-law} gives sufficient
conditions for both $\tau_r(x,y)$ and $N_r(y)$ to scale as
$r^{-h+o(1)}$ as $r\to0$, for $\mu_0$-almost every $x$.
When $A_N(r,y)$ scales as $r^dN^\beta$ up to arbitrarily
small errors in the exponents, we obtain $h=\frac{d}{\beta}$
(see Corollary~\ref{cor:log-cumulative-law}).

Our results apply to nonautonomous systems with fractal
attractors and persistently varying marginal distributions,
and reveal phenomena that have no counterpart in the
autonomous measure-preserving setting.
In particular, we establish a logarithm law for a
periodically forced solenoidal system whose marginal
distributions alternate between two measures with disjoint
fractal supports. 
Further examples illustrate how time-dependent accessibility
of the target can alter the classical relation between
hitting times and local dimension, either through intermittent
accessibility or through a radius-dependent delay in reaching
the target.

\smallskip
\noindent\textbf{Plan of the paper.}
Sections~\ref{sec:main-results} and~\ref{sec:main-proof}
state and prove the main theorem.
Section~\ref{sec:cumulative-criteria} gives criteria for
verifying its admissibility conditions, which are applied
to three examples in Section~\ref{sec:special-cases}.
Section~\ref{sec:elementary-proof} establishes lower
bounds without mixing.

\smallskip \noindent\textbf{AI disclosure.} AI was used primarily for proofreading the text and for improving its presentation and style. It proved helpful in optimizing and verifying some computations. All the ideas contained in this work are to be attributed to the authors.

\section{Cumulative exposure and hitting time}
\label{sec:main-results}

In this section, we introduce the sequential dynamical setting
and the cumulative-exposure scale, formulate our assumptions
on decay of correlations and cumulative admissibility,
and state the main logarithm law.

\subsection{Sequential dynamics and cumulative exposure}
\label{subsec:exposure-setting}

Let $(X,d)$ be a metric space, let $\mu_0$ be a Borel probability measure
on $X$, and let $T_n:X\to X$
be a sequence of Borel measurable maps for $n\geq 0$.
We denote sequential compositions by $T^{(n)}:=T_{n-1}\circ\cdots\circ T_0$ for $n\geq1$, 
with $T^{(0)}:=\id$,
and the \emph{distribution} of the system at time $n$ by
\begin{equation}\label{eq:marginal-definition}
\mu_n:=\big(T^{(n)}\big)_*\, \mu_0\ .
\end{equation}

For $x,y\in X$ and $r>0$, we define the \emph{first hitting time}
of the ball $B_r(y):=\{z\in X : d(z,y)<r\}$
\begin{equation}\label{eq:hitting-time}
\tau_r(x,y)
:=
\inf\big\{
n\geq1:T^{(n)}(x)\in B_r(y)
\big\}\ ,
\end{equation}
with the convention $\inf\varnothing=+\infty$.

\smallskip
For $N\geq1$, define the \emph{cumulative exposure}
to $B_r(y)$ up to time $N$ by
\begin{equation}\label{eq:cumulative-exposure}
A_N(r,y)
:=
\sum_{n=1}^{N}\mu_n(B_r(y))
=
\int_X
\sum_{n=1}^{N}
\1_{B_r(y)}\big(T^{(n)}(x)\big)
\,d\mu_0(x)\ .
\end{equation}
Thus $A_N(r,y)$ is the expected number of visits to $B_r(y)$
during the first $N$ iterations when the initial point is
sampled according to $\mu_0$. We also set $A_0(r,y):=0$.

In the autonomous measure-preserving case, one has
$A_N(r,y)=N\mu_0(B_r(y))$.
In the nonautonomous setting, cumulative exposure is still
non-decreasing in $N$, but its growth need not be linear
and it may remain constant over arbitrarily long time intervals.

\smallskip
For $a>0$, define the \emph{cumulative-exposure time at level $a$} by
\begin{equation}\label{eq:level-a-exposure-time}
N_r(a,y)
:=
\inf\{N\geq1:A_N(r,y)\geq a\}\ ,
\end{equation}
again with the convention $\inf\varnothing=+\infty$.
Thus $N_r(a,y)$ is the first time at which the expected
number of visits to $B_r(y)$ reaches or exceeds $a$.
The \emph{characteristic time} appearing in our logarithm
law corresponds to the level $a=1$:
\begin{equation}\label{eq:characteristic-time-main}
N_r(y):=N_r(1,y)\ .
\end{equation}
In particular, in the autonomous measure-preserving case,
$N_r(y)=\lceil\mu_0(B_r(y))^{-1}\rceil$
whenever $\mu_0(B_r(y))>0$.

Since $A_N(r,y)$ is non-decreasing in $r$ for each fixed $N$,
the characteristic time $N_r(y)$ is non-increasing in $r$.
This monotonicity will allow us to pass from a discrete
sequence of radii to the limit $r\searrow0$.

\subsection{Dynamical assumptions}
\label{subsec:dynamical-assumptions}

Let $\Lip_b(X)$ denote the space of bounded Lipschitz functions
$f:X\to\mathbb R$, endowed with the norm
\[
\|f\|_{\Lip}:=
\max\left\{
\sup_{x\in X}|f(x)|,\Lip(f)
\right\}\ ,
\qquad
\Lip(f):=\sup_{x\neq y}\frac{|f(x)-f(y)|}{d(x,y)}\ .
\]

Our main dynamical assumption is the following nonautonomous
version of superpolynomial decay of correlations.

\begin{definition}[Uniform superpolynomial decay of correlations]
\label{def:decay-correlations}
We say that the sequential system has uniform superpolynomial
decay of correlations with respect to $\mu_0$ if there exist
a constant $C_{\mathrm{cor}}>0$ and a non-increasing function
$\Phi:\mathbb N_{\geq 1}\to(0,\infty)$ satisfying
$\lim_{n\to\infty}n^q\Phi(n)=0$ for every $q>0$, such that
\begin{equation}\label{eq:correlation}
\left|
\int_X f(T^{(j)}(x))g(T^{(k)}(x))\,d\mu_0(x)
-\left(\int_X f\,d\mu_j\right)
 \left(\int_X g\,d\mu_k\right)
\right|
\leq C_{\mathrm{cor}}\Phi(k-j)
\|f\|_{\Lip}\|g\|_{\Lip}
\end{equation}
for every $0\leq j<k$ and every $f,g\in\Lip_b(X)$.
\end{definition}

If the initial point $x$ is distributed according to
$\mu_0$, then $T^{(j)}(x)$ and $T^{(k)}(x)$ have
distributions $\mu_j$ and $\mu_k$, respectively.
Thus the left-hand side of \eqref{eq:correlation}
is the absolute value of the covariance between the two
observations along the same trajectory.
The bound is uniform in $j$ and depends on the time
separation $k-j$.
In the autonomous measure-preserving case, all these
measures coincide and we recover the usual notion
of decay of correlations.

\begin{remark}[Loss of memory and decay of correlations]
\label{rem:memory-loss}
A sufficient condition for \eqref{eq:correlation} can be
formulated in terms of loss of memory for transfer operators. Let $L_n\nu:=(T_n)_*\nu$ be the transfer operator associated
with $T_n$ and write $L^{(j,k)}:=L_{k-1}\cdots L_j$.
Suppose that $\Bs\subseteq\Bw$ are normed vector spaces
of finite signed Borel measures on $X$ with $\|\cdot\|_w\leq\|\cdot\|_s$, and such that
\[
\left|\int_X g\,d\nu\right|\leq
\|g\|_{\Lip}\|\nu\|_w\ ,
\qquad
\|f\mu_j\|_s\leq C_{\mathrm{mult}}\|f\|_{\Lip}\ ,
\]
for every $\nu\in\Bw$, $j\geq0$ and $f,g\in\Lip_b(X)$,
where $f\mu_j\in\Bs$ and $C_{\mathrm{mult}}>0$ is
independent of $j$ and $f$. Assume uniform superpolynomial loss of memory from $\Bs$
to $\Bw$, namely that
\[
\|L^{(j,k)}\nu\|_w
\leq C_{\mathrm{mem}}\Phi(k-j)\|\nu\|_s
\]
for every $0\leq j<k$ and every $\nu\in\Bs$ with $\nu(X)=0$,
where $L^{(j,k)}\nu\in\Bw$, $C_{\mathrm{mem}}>0$ and $\Phi$
is as in Definition~\ref{def:decay-correlations}.

Indeed, setting $\nu_{j,f}:=(f-\int_X f\,d\mu_j)\mu_j$,
we have $\nu_{j,f}(X)=0$ and
$\|\nu_{j,f}\|_s\leq 2C_{\mathrm{mult}}\|f\|_{\Lip}$.
Writing $T^{(j,k)}:=T_{k-1}\circ\cdots\circ T_j$,
we have $T^{(k)}=T^{(j,k)}\circ T^{(j)}$.
Since $\mu_j=(T^{(j)})_*\mu_0$, the covariance
in \eqref{eq:correlation} equals
\[
\int_X\left(f-\int_X f\,d\mu_j\right)
g\circ T^{(j,k)}\,d\mu_j
=\int_X g\,dL^{(j,k)}\nu_{j,f}\ .
\]
Hence, by the above assumptions,
\[
\left|\int_X g\,dL^{(j,k)}\nu_{j,f}\right|
\leq
2C_{\mathrm{mem}}C_{\mathrm{mult}}
\Phi(k-j)\|f\|_{\Lip}\|g\|_{\Lip}\ .
\]

\end{remark}

\subsection{Cumulative admissibility and the main theorem}

The characteristic time $N_r(y)$ introduced in
\eqref{eq:characteristic-time-main} specifies when the expected
number of visits to $B_r(y)$ first reaches or exceeds one.
However, it gives no quantitative information on how cumulative
exposure grows before or after that time.
To establish a logarithm law, we require that the expected
number of visits be sufficiently small at earlier times
and sufficiently large at later times.
The following definition makes these requirements precise.

\begin{definition}[Admissible cumulative-exposure scale]
\label{def:admissible-scale}
A strictly decreasing sequence $(r_k)_{k\geq1}\subset\mathbb{R}^+$
with $r_k\to0$ is called admissible for the target $y\in X$
if, setting $N_k=N_{r_k}(y)$,
$N_k<\infty$ for every $k$, and the following properties hold.

\begin{enumerate}[label=\textup{(E\arabic*)}]

\item\label{item:E1}

The characteristic times satisfy
\begin{equation}\label{eq:log-regularity}
N_k\to\infty\ ,
\qquad
\lim_{k\to+\infty}
\frac{\log N_{k+1}}{\log N_k}=1\ .
\end{equation}

\item\label{item:E2}
For every $\varepsilon\in(0,1)$,
\begin{equation}\label{eq:early-exposure}
\sum_{k=1}^{\infty}
A_{\lfloor N_k^{1-\varepsilon}\rfloor}(r_k,y)
<\infty\ .
\end{equation}

\item\label{item:E3}
For every $\varepsilon\in(0,1)$, there exist constants
$c_\varepsilon,C_\varepsilon,b_\varepsilon,\gamma_\varepsilon>0$
and, for all sufficiently large $k$, Lipschitz functions
$\varphi_{k,\varepsilon}:X\to[0,1]$ such that
\begin{equation}\label{eq:lip-growth}
0\leq\varphi_{k,\varepsilon}
\leq\1_{B_{r_k}(y)}\ ,\qquad
\|\varphi_{k,\varepsilon}\|_{\Lip}
\leq
C_\varepsilon N_k^{b_\varepsilon}\ ,
\end{equation}
and, setting
$M_{k,\varepsilon}=\lfloor N_k^{1+\varepsilon}\rfloor$,
one has
\begin{equation}\label{eq:late-exposure}
\sum_{j=1}^{M_{k,\varepsilon}}
\int_X\varphi_{k,\varepsilon}\,d\mu_j
\geq
c_\varepsilon N_k^{\gamma_\varepsilon}\ .
\end{equation}

\end{enumerate}
\end{definition}

Condition \textup{(E1)} ensures that the characteristic
times diverge without large gaps on a logarithmic scale,
allowing interpolation between consecutive radii.
Condition \textup{(E2)} ensures summability of the
probabilities of excessively early visits.
Condition \textup{(E3)} requires the expected number of visits
within the first $\lfloor N_k^{1+\varepsilon}\rfloor$
iterations to grow at least as a positive power of $N_k$,
even when the indicator of the target is replaced by a
Lipschitz approximation from below whose Lipschitz norm
grows at most polynomially in $N_k$.
This allows us to exploit the superpolynomial decay of
correlations to control the probability of missing the target.

\begin{theorem}[General cumulative-exposure logarithm law]
\label{thm:cumulative-log-law}
Assume uniform superpolynomial decay of correlations
in the sense of Definition~\ref{def:decay-correlations}.
Let $y\in X$ and suppose that there exists an admissible
cumulative-exposure scale $(r_k)_{k\geq1}$ for $y$. Then, for $\mu_0$-almost every $x$, we have
\begin{equation}\label{eq:main-log-law}
\lim_{r\to0}
\frac{\log\tau_r(x,y)}{\log N_r(y)}
=1\ .
\end{equation}
\end{theorem}

\begin{remark}[Consequences of admissibility]
\label{rem:admissibility-consequences}
Admissibility implies that $N_r(y)<\infty$ for all sufficiently
small $r$ and that $N_r(y)\to\infty$ as $r\to0$.
Indeed, for $r_{k+1}<r\leq r_k$, monotonicity gives
$N_k\leq N_r(y)\leq N_{k+1}$, and \textup{(E1)} yields
$N_k\to\infty$.

Moreover, almost every orbit avoids the point $y$ at all
positive times. Indeed, fix $n\geq1$ and
$\varepsilon\in(0,1)$. Since $N_k\to\infty$ by \textup{(E1)}, we have $\lfloor N_k^{1-\varepsilon}\rfloor\geq n$  for all sufficiently large $k$, and hence
\[
\mu_0\{x:T^{(n)}(x)=y\}
=\mu_n(\{y\})
\leq A_{\lfloor N_k^{1-\varepsilon}\rfloor}(r_k,y)
\to 0
\]
by \textup{(E2)}.
\end{remark}

We emphasize that Theorem~\ref{thm:cumulative-log-law}
requires no prescribed scaling of $N_r(y)$ with respect
to the radius $r$. In particular, the logarithm law
\eqref{eq:main-log-law} does not require the existence
of the limit
\[
\lim_{r\to0}\frac{\log N_r(y)}{-\log r}\ .
\]
In Section~\ref{sec:cumulative-criteria} we give sufficient
conditions for the existence and computation of this exponent.

\section{Proof of the cumulative-exposure logarithm law}
\label{sec:main-proof}

\begin{proof}[Proof of Theorem~\ref{thm:cumulative-log-law}]

Let $(r_k)_{k\geq1}$ be an admissible sequence for $y$
and set $N_k=N_{r_k}(y)$.
We first observe that, up to passing to a subsequence,
we may assume that $N_k$ grows at least exponentially.
Indeed, choose $k_1$ sufficiently large so that $N_{k_1}\geq 2$, and define
$k_{j+1}:=\min\{k>k_j:N_k\geq 2N_{k_j}\}$. Then $N_{k_j}\geq 2^{j-1}N_{k_1}$, while minimality gives
\[
1\leq
\frac{\log N_{k_{j+1}}}{\log N_{k_j}}
\leq
\frac{\log N_{k_{j+1}}}{\log N_{k_{j+1}-1}}
\left(1+\frac{\log 2}{\log N_{k_j}}\right)
\to 1
\]
by \textup{(E1)}.
Since \textup{(E2)} and \textup{(E3)} are preserved under
passage to subsequences, we may relabel this subsequence
and assume that
\begin{equation}\label{eq:geometric-growth}
N_k\geq c_0 2^k
\end{equation}
for some $c_0>0$.
In particular, every negative power of $N_k$ is summable.

\smallskip
\noindent\emph{Step 1: exclusion of excessively early hits.}
Fix $\varepsilon\in(0,1)$ and set
$Q_{k,\varepsilon}=\lfloor N_k^{1-\varepsilon}\rfloor$.
By the union bound and \eqref{eq:marginal-definition},
\begin{equation}\label{eq:early-union-bound}
\mu_0\bigl(\tau_{r_k}(\cdot,y)\leq Q_{k,\varepsilon}\bigr)
\leq
\sum_{j=1}^{Q_{k,\varepsilon}}
\mu_0\bigl((T^{(j)})^{-1}(B_{r_k}(y))\bigr)
=
A_{Q_{k,\varepsilon}}(r_k,y)\ .
\end{equation}
The right-hand side is summable by \textup{(E2)}.
Hence the Borel--Cantelli lemma gives, for $\mu_0$-almost
every $x$,
\begin{equation}\label{eq:lower-sequence}
\tau_{r_k}(x,y)>N_k^{1-\varepsilon}
\end{equation}
for all sufficiently large $k$.

\smallskip\noindent \emph{Step 2: exclusion of excessively late hits.} Abbreviate $M_k=M_{k,\varepsilon}$ and
$\varphi_k=\varphi_{k,\varepsilon}$, and define
\[
Z_k(x)
:=
\sum_{j=1}^{M_k}\varphi_k(T^{(j)}(x))\ ,
\qquad
E_k
:=
\E_{\mu_0}(Z_k)
=
\sum_{j=1}^{M_k}\int_X\varphi_k\,d\mu_j\ .
\]
By \eqref{eq:late-exposure}, for all sufficiently large $k$,
we have
\begin{equation}\label{eq:expectation-lower}
E_k\geq c_\varepsilon N_k^{\gamma_\varepsilon}\ .
\end{equation}

Choose $0<\eta<\gamma_\varepsilon$,
set $q_k=\lfloor N_k^\eta\rfloor$, and define 
\[
    \xi_{j,k}(x):=\varphi_k(T^{(j)}(x))\quad \forall 1\leq j\leq M_k\ .
\]
We estimate the variance of $Z_k$ by separating pairs of
observations according to their temporal distance. Fix $k_0\geq 1$ sufficiently large so that \eqref{eq:lip-growth}, \eqref{eq:late-exposure} and $q_k\geq 1$ hold for all $k\geq k_0$, and assume $k\geq k_0$ below.
Since $0\leq\xi_{j,k}\leq1$, we have
$\sum_{j=1}^{M_k}\Var(\xi_{j,k})\leq E_k$ and $\left|\operatorname{Cov}(\xi_{j,k},\xi_{\ell,k})\right|
\leq \E(\xi_{j,k})$. Consequently,
\[
\sum_{\substack{1\leq j<\ell\leq M_k\\
\ell-j<q_k}}
\left|\operatorname{Cov}(\xi_{j,k},\xi_{\ell,k})\right|
\leq q_kE_k\ .
\]
For $\ell-j\geq q_k$, the correlation
bound~\eqref{eq:correlation} gives $\left|\operatorname{Cov}(\xi_{j,k},\xi_{\ell,k})\right|
\leq
C_{\mathrm{cor}}\Phi(q_k)\|\varphi_k\|_{\Lip}^2$. Combining these estimates, we obtain $\Var(Z_k)
\leq
(1+2q_k)E_k
+C_{\mathrm{cor}}M_k^2\|\varphi_k\|_{\Lip}^2\Phi(q_k)$. Dividing by $E_k^2$ and using
\eqref{eq:lip-growth}, \eqref{eq:expectation-lower}
and $M_k\leq N_k^{1+\varepsilon}$, we get
\[
\frac{\Var(Z_k)}{E_k^2}
\leq
C_\varepsilon'
N_k^{\eta-\gamma_\varepsilon}
+
C_\varepsilon'
N_k^{2(1+\varepsilon+b_\varepsilon-\gamma_\varepsilon)}
\Phi(\lfloor N_k^\eta\rfloor)\ .
\]
Since $\Phi$ decays superpolynomially and $\eta>0$,
the second term is $O(N_k^{-q})$ for every $q>0$.
Both terms are therefore summable by
\eqref{eq:geometric-growth} and the choice
$\eta<\gamma_\varepsilon$.
Hence
\begin{equation}\label{eq:variance-summable}
\sum_{k=k_0}^{\infty}
\frac{\Var(Z_k)}{E_k^2}<\infty\ .
\end{equation}
Since $0\leq\varphi_k\leq\1_{B_{r_k}(y)}$,
the event $\{\tau_{r_k}(\cdot,y)>M_k\}$ implies $Z_k=0$.
By Chebyshev's inequality,
\begin{equation}\label{eq:late-chebyshev}
\mu_0\bigl(\tau_{r_k}(\cdot,y)>M_k\bigr)
\leq
\mu_0(Z_k=0)
\leq
\frac{\Var(Z_k)}{E_k^2}\ .
\end{equation}
It follows from \eqref{eq:variance-summable} and the
Borel--Cantelli lemma that, for $\mu_0$-almost every $x$,
\begin{equation}\label{eq:upper-sequence}
\tau_{r_k}(x,y)\leq N_k^{1+\varepsilon}
\end{equation}
for all sufficiently large $k$.

Combining \eqref{eq:lower-sequence}
and \eqref{eq:upper-sequence} and taking a countable
sequence $\varepsilon\searrow0$, we obtain
\begin{equation}\label{eq:sequence-limit}
\lim_{k\to\infty}
\frac{\log\tau_{r_k}(x,y)}{\log N_k}
=1
\end{equation}
for $\mu_0$-almost every $x$.

\smallskip\noindent  \emph{Step 3: interpolation between consecutive radii.} Let $r_{k+1}<r\leq r_k$. By monotonicity, we have $\tau_{r_k}(x,y)
\leq
\tau_r(x,y)
\leq
\tau_{r_{k+1}}(x,y)$ and $
N_k\leq N_r(y)\leq N_{k+1}$. Hence, for sufficiently large $k$,
\[
\frac{\log \tau_{r_k}(x,y)}{\log N_k}\,
\frac{\log N_k}{\log N_{k+1}}
\leq
\frac{\log\tau_r(x,y)}{\log N_r(y)}
\leq
\frac{\log \tau_{r_{k+1}}(x,y)}{\log N_{k+1}}\,
\frac{\log N_{k+1}}{\log N_k}\ ,
\]
and both outer expressions tend to $1$ as $r\to 0$ by
\eqref{eq:sequence-limit} and \eqref{eq:log-regularity}.
\end{proof}

\begin{remark}[Nonstationary stochastic processes]
\label{rem:stochastic-processes}
The proof applies more generally to any possibly
nonstationary stochastic process $(X_n)_{n\geq0}$
taking values in a metric space.
Indeed, it only uses the marginal distributions
$\mu_n$ of $X_n$, the cumulative admissibility conditions
and the correlation bound
\[
\left|\operatorname{Cov}(f(X_j),g(X_k))\right|
\leq C_{\mathrm{cor}}\Phi(k-j)
\|f\|_{\Lip}\|g\|_{\Lip}
\]
for bounded Lipschitz observables.
Under these assumptions, the same logarithm law holds
almost surely for
$\tau_r(y):=\inf\{n\geq1:X_n\in B_r(y)\}$.
\end{remark}

\section{Verifying the admissibility conditions}
\label{sec:cumulative-criteria}

We give sufficient conditions for the admissibility
requirements of Definition~\ref{def:admissible-scale}
in terms of cumulative exposure to balls. Proposition~\ref{prop:inner-ball-criterion} reduces condition \textup{(E3)} to cumulative exposure on concentric inner balls. Theorems~\ref{thm:threshold-law} and~\ref{thm:cumulative-profile-law} then cover two complementary regimes: a nonseparable polynomial threshold around a critical scale $r^{-h}$, and a separable profile $p(r)N^\beta$, where $p(r)$ need not follow a power law. Finally, Corollary~\ref{cor:log-cumulative-law} deduces an approximate-exponent criterion from Theorem~\ref{thm:threshold-law}. 
Throughout the remainder of the paper, all comparison constants in
$\asymp$ are uniform in $r$ and $N$ over the stated ranges.

\subsection{An inner-ball criterion}

We first show that condition \textup{(E3)} can be verified using concentric inner balls whose radial gap shrinks at most polynomially in $N_k$.

\begin{proposition}[Cumulative inner-ball criterion]
\label{prop:inner-ball-criterion}
Fix $y\in X$ and let $r_k\searrow0$ be a strictly decreasing
sequence with $N_k=N_{r_k}(y)<\infty$ satisfying \textup{(E1)}
and \textup{(E2)}. Suppose that for each $\varepsilon\in(0,1)$
there are radii $s_{k,\varepsilon}\in(0,r_k)$
and constants $b_\varepsilon,\gamma_\varepsilon,
c_\varepsilon,c'_\varepsilon>0$ such that,
for all sufficiently large $k$,
\begin{gather}
r_k-s_{k,\varepsilon}
\geq c_\varepsilon N_k^{-b_\varepsilon}
\ ,\label{eq:inner-gap-cost}\\
A_{\lfloor N_k^{1+\varepsilon}\rfloor}(s_{k,\varepsilon},y)
\geq c'_\varepsilon N_k^{\gamma_\varepsilon}
\ .\label{eq:inner-ball-exposure}
\end{gather}
Then $(r_k)_{k\geq 1}$ is admissible. 
\end{proposition}

\begin{proof}
Define $\varphi_{k,\varepsilon}(x)
:=\min\left\{1,\max\big\{0,
\frac{r_k-d(x,y)}{r_k-s_{k,\varepsilon}}\big\}\right\}$. Since $x\mapsto d(x,y)$ is $1$-Lipschitz, the function $\varphi_{k,\varepsilon}$ has Lipschitz constant at most $(r_k-s_{k,\varepsilon})^{-1}$, equals $1$
on $B_{s_{k,\varepsilon}}(y)$, vanishes outside
$B_{r_k}(y)$, and takes values in $[0,1]$. Moreover, we have $\|\varphi_{k,\varepsilon}\|_{\Lip}
\leq\max\big\{1,(r_k-s_{k,\varepsilon})^{-1}\big\}
\leq C_\varepsilon' N_k^{b_\varepsilon}$.
Its cumulative expectation up to $\lfloor N_k^{1+\varepsilon}\rfloor$
is at least the left-hand side of \eqref{eq:inner-ball-exposure}.
Thus \textup{(E3)} holds.
\end{proof}

\begin{remark}
The inner radius may depend on both $k$ and $\varepsilon$.
No comparison of the two ball masses at individual times is needed.
If $r_k^{-1}$ grows at most polynomially in $N_k$, taking
$s_{k,\varepsilon}=\lambda r_k$ with a fixed $\lambda\in(0,1)$
automatically gives \eqref{eq:inner-gap-cost}.
\end{remark}

\subsection{A polynomial threshold without a separable profile}
We consider a critical time scale $r^{-h}$ such that,
over $\lfloor r^{-t}\rfloor$ iterations, the expected
number of visits tends to zero for $t<h$ and to infinity
for $t>h$, in both cases at least at a polynomial rate.
\begin{assumption}[Cumulative polynomial threshold]
\label{ass:cumulative-threshold}
Fix $y\in X$ and suppose that there exists $h>0$ such that, for every $u\in(0,h)$,
there are constants $a_u,b_u,c_u,C_u>0$ such that
\begin{gather}
A_{\lfloor r^{-(h-u)}\rfloor}(r,y)
\leq C_u r^{a_u}\ ,\label{eq:threshold-early}\\
A_{\lfloor r^{-(h+u)}\rfloor}(r,y)
\geq c_u r^{-b_u}\label{eq:threshold-late}
\end{gather}
for all sufficiently small $r>0$. The radius threshold may depend on $u$.
\end{assumption}

\begin{theorem}[Logarithm law from a cumulative threshold]
\label{thm:threshold-law}
Assume uniform superpolynomial decay of correlations
in the sense of Definition~\ref{def:decay-correlations}
and suppose that Assumption~\ref{ass:cumulative-threshold}
holds.
Then $N_r(y)<\infty$ for all sufficiently small $r$, and
\begin{equation}\label{eq:threshold-scale-exponent}
\lim_{r\to0}\frac{\log N_r(y)}{-\log r}=h\ .
\end{equation}
Moreover, for $\mu_0$-almost every $x$,
\begin{equation}\label{eq:threshold-hitting-exponent}
\lim_{r\to0}\frac{\log\tau_r(x,y)}{\log N_r(y)}=1\ ,
\qquad
\lim_{r\to0}\frac{\log\tau_r(x,y)}{-\log r}=h\ .
\end{equation}
\end{theorem}

\begin{proof}
Fix $u\in(0,h)$. For sufficiently small $r$, the right-hand side of
\eqref{eq:threshold-early} is less than one, whereas the right-hand side
of \eqref{eq:threshold-late} is greater than one. Hence $\lfloor r^{-(h-u)}\rfloor<N_r(y)
\leq\lfloor r^{-(h+u)}\rfloor$.
Taking logarithms, and then letting $u\searrow 0$, proves
\eqref{eq:threshold-scale-exponent}.

\smallskip Fix an integer $k_0\geq 1$ large enough such that $N_{e^{-k}}(y)<\infty$ for all $k>k_0$, and set $r_k=e^{-(k+k_0)}$ for each $k\geq 1$ and $N_k=N_{r_k}(y)$. Then
\begin{equation}\label{eq:threshold-Nk-growth}
\log N_k=h(k+k_0)+o(k)=hk+o(k)\ .
\end{equation}
This gives \textup{(E1)}. 

Fix $\varepsilon\in(0,1)$, put
$u=\frac{h\varepsilon}{2}$, and write $a=a_u$, $b=b_u$. Since $h(1-\varepsilon)<h-u$, \eqref{eq:threshold-Nk-growth}
gives $N_k^{1-\varepsilon}\leq r_k^{-(h-u)}$ for large $k$.
By monotonicity in time and \eqref{eq:threshold-early},
\[
A_{\lfloor N_k^{1-\varepsilon}\rfloor}(r_k,y)
\leq C_u r_k^a=C_u e^{-a(k+k_0)}\ .
\]
This bound is summable in $k$, proving \textup{(E2)}.

For the inner-ball criterion, take $s_k=\frac{r_k}{2}$. By \eqref{eq:threshold-Nk-growth}, we have $\frac{hk}{2}\leq \log N_k\leq 2hk$ for all sufficiently large $k$.
Since $h(1+\varepsilon)>h+u$, we have $\lfloor N_k^{1+\varepsilon}\rfloor
\geq\lfloor s_k^{-(h+u)}\rfloor$
for large $k$. Applying \eqref{eq:threshold-late} at radius $s_k$ yields
\begin{equation*}
A_{\lfloor N_k^{1+\varepsilon}\rfloor}(s_k,y)
\geq c_u s_k^{-b}
\geq c_u' N_k^{b/(2h)}\ .
\end{equation*}
Moreover, the lower bound $\log N_k\geq \frac{hk}{2}$  gives $(r_k-s_k)^{-1}=2e^{k+k_0}\leq2e^{k_0}N_k^{2/h}$, and Proposition~\ref{prop:inner-ball-criterion} proves admissibility.
Theorem~\ref{thm:cumulative-log-law}, combined with
\eqref{eq:threshold-scale-exponent}, gives both limits in
\eqref{eq:threshold-hitting-exponent}.
\end{proof}

\begin{remark}[An exposure exponent]
\label{rem:exposure-exponent}
One way to verify Assumption~\ref{ass:cumulative-threshold} is to show that
\begin{equation*}
F(t):=\lim_{r\to0}
\frac{\log A_{\lfloor r^{-t}\rfloor}(r,y)}{-\log r}
\end{equation*}
exists for each $t>0$ with $t\ne h$, with $F(t)<0$ for $0<t<h$ and $F(t)>0$ for
$t>h$. Here $\log0=-\infty$ is allowed. Indeed, the strict signs give
polynomial upper and lower bounds at each fixed $t=h-u$ and $t=h+u$.
No uniformity in $t$, linearity of $F$, or value of $F(h)$ is needed.
\end{remark}

\subsection{Cumulative profiles with polynomial temporal growth}

We now consider the case where cumulative exposure is
comparable to $p(r)N^\beta$, with separate dependence
on the target radius and the observation time.
Here $\beta=1$ corresponds to linear growth of the expected
number of visits, as in the autonomous measure-preserving
case, while $\beta<1$ allows for intermittent accessibility.
In contrast to Theorem~\ref{thm:threshold-law}, no power-law scaling of $p(r)$ is required, at the cost of assuming a separable profile.

\begin{assumption}[Cumulative profile]
\label{ass:cumulative-profile}

Fix $y\in X$. Suppose that for some $0<\beta\leq1$, integer
$N_0\geq1$, function $p:(0,r_0)\to(0,\infty)$ and constants
$c_-,c_+>0$,
\begin{equation}\label{eq:cumulative-profile}
c_-p(r)N^\beta\leq A_N(r,y)\leq c_+p(r)N^\beta\ ,
\qquad N\geq N_0,\quad 0<r<r_0\ .
\end{equation}
Assume further that for some $\lambda\in(0,1)$ and
$\alpha,C_p>0$,
\begin{gather}
\lim_{r\to0}\frac{\log p(\lambda r)}{\log p(r)}=1\ ,
\label{eq:inner-mass-profile}\\
p(r)\leq C_p r^\alpha\ ,\qquad 0<r<r_0\ .
\label{eq:polynomial-spatial-profile}
\end{gather}
\end{assumption}

The bounds in \eqref{eq:cumulative-profile} allow individual
target probabilities to vanish. Since $A_N(r,y)\leq N$,
they require $\beta\leq1$. We impose neither continuity nor
strict monotonicity on $p$. Condition~\eqref{eq:inner-mass-profile}
allows $\frac{p(\lambda r)}{p(r)}$ to tend to zero. For example,
$p(r)=\exp\big(-(\log\frac{1}{r})^2\big)$ satisfies both spatial conditions
for small $r$.

\begin{theorem}[Logarithm law under a cumulative profile]
\label{thm:cumulative-profile-law}
Assume uniform superpolynomial decay of correlations
in the sense of Definition~\ref{def:decay-correlations} and Assumption~\ref{ass:cumulative-profile}. Then, as $r\to 0$, we have
\begin{equation}\label{eq:Nr-profile-comparison}
N_r(y)\asymp p(r)^{-1/\beta}\ .
\end{equation}
For $\mu_0$-almost every $x$,
\begin{equation}\label{eq:cumulative-profile-law}
\lim_{r\to0}\frac{\log\tau_r(x,y)}{\log N_r(y)}=1\ ,
\qquad
\lim_{r\to0}\frac{\log\tau_r(x,y)}{\log p(r)^{-1}}
=\frac1\beta\ .
\end{equation}
In particular, if $\lim_{r\to0}\frac{\log p(r)}{\log r}=d\in(0,\infty)$,
then for $\mu_0$-almost every $x$,
\begin{equation}\label{eq:cumulative-power-law}
\lim_{r\to0}\frac{\log\tau_r(x,y)}{-\log r}=\frac d\beta\ .
\end{equation}
\end{theorem}

\begin{proof}
First, $A_{N_0}(r,y)\leq c_+p(r)N_0^\beta\to0$ as $r\to 0$, so the level-one
time is greater than $N_0$ for sufficiently small $r$. The cumulative
lower bound shows that it is finite, since $A_{\big\lceil(c_-p(r))^{-1/\beta}\big\rceil}(r,y)\geq1$ for small $r$. The upper bound, evaluated at $N_r(y)$, gives
\begin{equation*}
(c_+p(r))^{-1/\beta}\leq N_r(y)
\leq\big\lceil(c_-p(r))^{-1/\beta}\big\rceil\ .
\end{equation*}
This proves \eqref{eq:Nr-profile-comparison}, and in particular
$N_r(y)\to\infty$ as $r\to 0$.

Choose $r_*\in(0,r_0)$ sufficiently small and set
$r_k=r_*\lambda^k$, $N_k=N_{r_k}(y)$. By
\eqref{eq:Nr-profile-comparison} and
\eqref{eq:polynomial-spatial-profile}, for some $c>0$,
\begin{equation}\label{eq:profile-Nk-growth}
p(r_k)\asymp N_k^{-\beta}\ ,
\qquad N_k\geq c\,\lambda^{-k\alpha/\beta}\ .
\end{equation}
Since $\log N_k=-\beta^{-1}\log p(r_k)+O(1)$ and
$r_{k+1}=\lambda r_k$, condition~\eqref{eq:inner-mass-profile}
gives $\frac{\log N_{k+1}}{\log N_k}\to1$. This proves \textup{(E1)}.

Fix $\varepsilon\in(0,1)$. Since $N_k\to\infty$, we have $\lfloor N_k^{1-\varepsilon}\rfloor\geq N_0$ for all sufficiently large $k$, and \eqref{eq:cumulative-profile} together with \eqref{eq:profile-Nk-growth} gives 
\[
A_{\lfloor N_k^{1-\varepsilon}\rfloor}(r_k,y)
\leq c_+p(r_k)N_k^{\beta(1-\varepsilon)}
\leq C N_k^{-\beta\varepsilon}\ .
\]
The last bound is summable by \eqref{eq:profile-Nk-growth},
so \textup{(E2)} holds.

For \textup{(E3)}, take $s_k=r_{k+1}=\lambda r_k$. Then
\[
(r_k-s_k)^{-1}
=\frac{r_k^{-1}}{1-\lambda}
\leq C p(r_k)^{-1/\alpha}
\leq C' N_k^{\beta/\alpha}\ .
\]
By \textup{(E1)}, $N_{k+1}\leq N_k^{1+\varepsilon/2}$
for large $k$. Applying \eqref{eq:cumulative-profile} at
radius $r_{k+1}$ and using \eqref{eq:profile-Nk-growth}, we obtain
\[
A_{\lfloor N_k^{1+\varepsilon}\rfloor}(r_{k+1},y)
\geq c\,p(r_{k+1})N_k^{\beta(1+\varepsilon)}
\geq c'\left(\frac{N_k^{1+\varepsilon}}{N_{k+1}}\right)^\beta
\geq c' N_k^{\beta\varepsilon/2}\ .
\]
Proposition~\ref{prop:inner-ball-criterion} now gives admissibility.
Theorem~\ref{thm:cumulative-log-law} and
$\log N_r(y)=-\beta^{-1}\log p(r)+O(1)$ yield
\eqref{eq:cumulative-profile-law} and \eqref{eq:cumulative-power-law}.
\end{proof}

One way to verify \eqref{eq:cumulative-profile} is through instantaneous
target masses. Suppose that $p$ satisfies the spatial and regularity
conditions of Assumption~\ref{ass:cumulative-profile} and that
$c_-w_np(r)\leq\mu_n(B_r(y))\leq c_+w_np(r)$ for all $n\geq1$ and
$0<r<r_0$, with $w_n\geq0$. If $\sum_{n=1}^Nw_n\asymp N^\beta$
for some $0<\beta\leq1$, summation gives
$A_N(r,y)\asymp p(r)N^\beta$, so Theorem~\ref{thm:cumulative-profile-law}
applies under its dynamical hypotheses. Uniform instantaneous profiles
correspond to $w_n=1$ and $\beta=1$. For $w_n=n^{-a}$ with $0\leq a<1$,
one has $\beta=1-a$, giving the hitting-time exponent $\frac{d}{1-a}$ when
$p(r)=r^d$.

\subsection{Cumulative bounds with arbitrarily small exponent errors}

The next criterion allows arbitrarily small errors in both
exponents of $r^dN^\beta$. It requires bounds for all sufficiently
small radii and all sufficiently large times, whereas
Assumption~\ref{ass:cumulative-threshold} only tests exposure
along specific time scales.

\begin{assumption}[Logarithmic cumulative exponents]
\label{ass:log-cumulative}
Fix $y\in X$ and suppose that there exist $d>0$ and $0<\beta\leq1$ such that, for
every $\delta\in(0,\min\{d,\beta\})$, there are
$r_\delta\in(0,1)$, an integer $N_\delta\geq1$, and  constants
$c_\delta,C_\delta>0$ such that
\begin{equation}\label{eq:log-cumulative-bounds}
c_\delta r^{d+\delta}N^{\beta-\delta}
\leq A_N(r,y)
\leq C_\delta r^{d-\delta}N^{\beta+\delta}
\end{equation}
for every $0<r<r_\delta$ and integer $N\geq N_\delta$.
In particular, the radius and time thresholds are independent of each
other once $\delta$ is fixed.
\end{assumption}

\begin{corollary}[Logarithm law from cumulative exponents]
\label{cor:log-cumulative-law}
Assume uniform superpolynomial decay of correlations
in the sense of Definition~\ref{def:decay-correlations}
and Assumption~\ref{ass:log-cumulative}. Then
\begin{equation}\label{eq:log-cumulative-scale}
\lim_{r\to0}\frac{\log N_r(y)}{-\log r}=\frac d\beta\ .
\end{equation}
For $\mu_0$-almost every $x$,
\begin{equation}\label{eq:log-cumulative-law}
\lim_{r\to0}\frac{\log\tau_r(x,y)}{\log N_r(y)}=1\ ,
\qquad
\lim_{r\to0}\frac{\log\tau_r(x,y)}{-\log r}=\frac d\beta\ .
\end{equation}
\end{corollary}

\begin{proof}

Fix $t>0$. Substituting $N=\lfloor r^{-t}\rfloor$ in
\eqref{eq:log-cumulative-bounds} gives, for each admissible $\delta$
and all sufficiently small $r$,
\[
c'_\delta r^{d-\beta t+\delta(1+t)}
\leq A_{\lfloor r^{-t}\rfloor}(r,y)
\leq C_\delta r^{d-\beta t-\delta(1+t)}\ .
\]
Taking logarithms, dividing by $-\log r$ and letting first
$r\to0$ and then $\delta\to0$, we obtain
$F(t)=\beta t-d$ in the notation of Remark~\ref{rem:exposure-exponent}.
Thus $F$ changes sign at $h=\frac{d}{\beta}$, and
Theorem~\ref{thm:threshold-law} applies.
\end{proof}

\section{Examples}
\label{sec:special-cases}

We consider three ways in which access to a target can vary over time.
In a periodically forced solenoid, the hitting-time exponent equals
the local dimension of the measure averaged over one period.
Restricting access to square times or delaying access by an amount
that depends on the radius changes the exponent.
The first two examples illustrate Theorem~\ref{thm:cumulative-profile-law}.
The third has a nonseparable exposure profile and illustrates
Theorem~\ref{thm:threshold-law}.

\subsection{A periodically forced solenoid}
\label{subsec:periodic-solenoid}

We consider a periodically forced version of the solenoidal
maps studied in~\cite[Section~3]{GalatoloFaranda2025}.
We show that, although the marginal distributions alternate
asymptotically between two measures with disjoint fractal
supports, the hitting-time exponent for Lebesgue-typical
initial conditions coincides with the local dimension of
the measure averaged over one period.

Let $X=\mathbb T\times\overline{\mathbb D}$, equipped with
the maximum product metric, where $\mathbb T=\mathbb R/\mathbb Z$
and $\overline{\mathbb D}$ is the closed unit disk in $\mathbb C$.
Set $\lambda=\frac{1}{8}$ and define
\[
F_n(\theta,z)
=\bigl(2\theta\bmod 1,\lambda z+b_ne^{2\pi i\theta}\bigr)\ ,
\qquad
b_{2j}=\tfrac13,\quad  b_{2j+1}=\tfrac12\ ,
\]
for all $j\in\mathbb{Z}$.
Over each base point, the two inverse branches of the
doubling map give rise to two fiber disks of radius
$\lambda$ whose centers are $2b_n$ apart.
The branches are thus uniformly separated.

\smallskip
\noindent\emph{The periodic family of measures.}
Let $(\omega_j)_{j\in\mathbb Z}$ be a two-sided sequence
of independent random variables taking values in $\{0,1\}$
with equal probabilities. Define
\[
\theta_n=\sum_{j=0}^{\infty}
\frac{\omega_{n+j}}{2^{j+1}}\ ,
\qquad
z_n=\sum_{j=1}^{\infty}
\lambda^{j-1}b_{n-j}e^{2\pi i\theta_{n-j}}\ .
\]
The second expression is obtained by iterating the
contracting fiber maps from the infinite past.
Then $\theta_n$ is uniformly distributed on $\mathbb T$
and $F_n(\theta_n,z_n)=(\theta_{n+1},z_{n+1})$.
By periodicity, the law of $(\theta_n,z_n)$ depends only
on the parity of $n$.
Denoting the two laws by $\nu_0$ and $\nu_1$, we have
$(F_0)_*\nu_0=\nu_1$ and $(F_1)_*\nu_1=\nu_0$.

Write $K_i=\operatorname{supp}\nu_i$ for $i=0,1$.
Since $|z_n|\leq\sup_j \frac{b_j}{1-\lambda}=\frac{4}{7}$, we have
$\bigl||z_{n+1}|-b_n\bigr|\leq\frac{1}{14}$.
The corresponding annuli are disjoint, so
$d(K_0,K_1)>0$.

More generally, if the initial distribution $\mu_0$ projects
onto Lebesgue measure on the base, coupling initial points
with the same base coordinate and using fiber contraction gives
\[
\left|\int_X f\,d\mu_n-
\int_X f\,d\nu_{n\bmod 2}\right|
\leq 2\lambda^n\Lip(f)
\]
for every Lipschitz function $f$.
Thus the even and odd marginals converge weakly to
$\nu_0$ and $\nu_1$, respectively.

\smallskip
\noindent\emph{Local dimension.}
We claim that $\nu_i(B_r(y))\asymp r^{4/3}$ uniformly
for $y\in K_i$ and sufficiently small $r$.
Indeed, conditional on the base coordinate $\theta_n$,
the past digits independently select the successive
inverse branches.
Fixing the first $k$ such digits determines a fiber
cylinder of conditional mass $2^{-k}$ and diameter
at most $2\lambda^k$.
Two cylinders first differing at the $j$-th inverse
branch are separated by at least
$(2\min_n b_n-2\lambda)\lambda^{j-1}$.

Choosing $\lambda^k\leq r<\lambda^{k-1}$, the separation
estimate implies that any fiber disk of radius $r$ meets
at most a uniformly bounded number of $k$-cylinders.
If its center belongs to the fiber attractor, it also
contains the $(k+1)$-cylinder through its center, since
$2\lambda^{k+1}<r$.
Hence the conditional mass of such a disk is comparable
to $2^{-k}\asymp r^{1/3}$.

Each fixed inverse history defines a local Lipschitz
graph over the base, with a uniform Lipschitz bound.
Indeed, varying the base coordinate by $\delta$ changes
its $j$-th preimage by $2^{-j}\delta$, and
$\sum_{j\geq1}\lambda^{j-1}2^{-j}<\infty$.
Consequently, for base coordinates within $cr$ of that
of $y$, with $c>0$ sufficiently small, the fiber section
of $B_r(y)$ contains a disk of radius $\frac{r}{2}$ centered
on the fiber attractor.
Integration over the base gives the additional factor
$r$ in the lower bound. The upper bound follows from
the same cylinder count, valid for arbitrary disk centers.

\smallskip
\noindent\emph{Decay of correlations and hitting times.}
The symbolic representation above also gives
\eqref{eq:correlation} for $\mu_0=\nu_0$.
Indeed, truncating the binary expansions at time $j+m$
and discarding the fiber history before time $j-m$,
we approximate $X_j=(\theta_j,z_j)$ using only the digits
$\omega_{j-m},\ldots,\omega_{j+m}$, with uniform error
$O(2^{-m}+\lambda^m)$.
For $j<k$, choosing $m=\lfloor\frac{k-j}{3}\rfloor$ yields
independent approximations of $X_j$ and $X_k$, since
the corresponding blocks of digits are disjoint. Hence
\[
|\operatorname{Cov}(f(X_j),g(X_k))|
\leq C\,2^{-(k-j)/3}\|f\|_{\Lip}\|g\|_{\Lip}\ .
\]

Let $\bar\nu=\frac{\nu_0+\nu_1}{2}$.
Since the marginal distributions alternate between
$\nu_0$ and $\nu_1$, for $N\geq2$, $y\in K_0\cup K_1$
and sufficiently small $r$ we have
\[
A_N(r,y)
=\left\lfloor\tfrac N2\right\rfloor\nu_0(B_r(y))
+\left\lceil\tfrac N2\right\rceil\nu_1(B_r(y))
\asymp N\bar\nu(B_r(y))
\asymp Nr^{4/3}\ .
\]
Theorem~\ref{thm:cumulative-profile-law}, applied with
$p(r)=r^{4/3}$ and $\beta=1$, therefore gives
\begin{equation}\label{eq:solenoid-log-law}
\lim_{r\to0}\frac{\log\tau_r(x,y)}{-\log r}
=d_{\bar\nu}(y)=\frac43
\end{equation}
for each fixed $y\in K_0\cup K_1$ and $\nu_0$-almost
every $x$.

\smallskip
\noindent\emph{Lebesgue-typical initial conditions.}
We finally show that \eqref{eq:solenoid-log-law} holds
for Lebesgue-almost every initial point in the solid torus.

Let $D(\theta)=2\theta\bmod1$ and write $y=(\theta_*,z_*)$.
For $r_k=2^{-k}$, invariance of Lebesgue measure $m$
on the base gives 
\[
m\left\{\theta:\min_{1\leq j\leq k}
d_{\mathbb T}(D^j\theta,\theta_*)<r_k\right\}
\leq 2kr_k\ .
\]
By Borel--Cantelli, for $m$-almost every $\theta$
and all sufficiently large $k$, no point of the fiber
over $\theta$ enters $B_{r_k}(y)$ during the first
$k$ iterations.
Since $\nu_0$ projects onto $m$, for almost every such
$\theta$ there exists $z'$ such that
$x'=(\theta,z')$ satisfies \eqref{eq:solenoid-log-law}.
For any $x=(\theta,z)$ in the same fiber and $n\geq k$,
uniform contraction gives
\[
d(F^{(n)}(x),F^{(n)}(x'))
\leq 2\lambda^n\leq \frac{r_k}{2}\ .
\]
Hence, for all sufficiently large $k$, we have $\tau_{2r_k}(x',y)
\leq\tau_{r_k}(x,y)
\leq\tau_{r_k/2}(x',y)$. Taking logarithms and interpolating between consecutive
dyadic radii proves \eqref{eq:solenoid-log-law} for
$m$-almost every $\theta$ and every
$z\in\overline{\mathbb D}$.

\subsection{A target accessible at square times}
\label{subsec:square-times}

In the solenoid, the target is accessible at every other iterate.
We now restrict access to a set of times of zero density.

\smallskip Let $X=\mathbb T\times\{0,1\}$, where $\mathbb T=\mathbb R/\mathbb Z$
has its usual circle distance and $X$ has the maximum product metric
with the discrete distance on $\{0,1\}$. Let $m$ be normalized
Lebesgue measure on $\mathbb T$. Set $a_0=0$ and, for each $n\geq1$, set
$a_n=1$ if $n$ is a perfect square, and $a_n=0$ otherwise. Let $D(t)=2t\bmod 1$ for each $t\in \mathbb{T}$. For $n\geq 0$ and $(t,i)\in X$, define
\[
  T_n(t,i):=(D(t),a_{n+1})\ .
\]
Set $\mu_0:=m\otimes\delta_0$. Then, at time $n$, the marginal is $\mu_n=m\otimes\delta_{a_n}$, because $D$
preserves $m$ and the second coordinate is deterministic. In particular, the marginals have two distinct subsequential
limits. For any $y=(s,1)$ and $0<r<\frac{1}{2}$, we have $\mu_n(B_r(y))=2r a_n$, and hence
\[
  A_N(r,y)=2r\lfloor\sqrt N\rfloor\ ,\qquad
  N_r(y)=\left\lceil(2r)^{-1}\right\rceil^2\ .
\]

To verify~\eqref{eq:correlation}, let $P$ be the transfer operator
of $D$ with respect to $m$. For $\ell\geq1$ and Lipschitz $h$,
the inverse branches of $D^\ell$ give
\[
(P^\ell h)(t)=2^{-\ell}\sum_{q=0}^{2^\ell-1}
 h\left(\frac{t+q}{2^\ell}\right)\ ,
\qquad
\left\|P^\ell h-\int_{\mathbb T}h\,dm\right\|_\infty
\leq 2^{-\ell}\Lip(h)\ .
\]
Indeed, the sum samples $h$ once in each dyadic interval of
length $2^{-\ell}$, on which its oscillation is at most
$2^{-\ell}\Lip(h)$. By duality, applying this estimate to
$f(\cdot,a_j)$ and testing against $g(\cdot,a_k)$ bounds
the left-hand side of~\eqref{eq:correlation} by
$2^{-(k-j)}\Lip(f)\|g\|_\infty$, uniformly in $j$.
This argument applies to every deterministic binary sequence
$(a_n)$ with $a_0=0$.

Since
$A_N(r,y)\asymp rN^{1/2}$, Theorem~\ref{thm:cumulative-profile-law}, applied with $p(r)=r$, $\beta=\frac{1}{2}$, and $N_0=1$, gives for each fixed $y=(s,1)$
\[
  \lim_{r\to0}\frac{\log\tau_r(x,y)}{-\log r}=2\ ,
\]
for $\mu_0$-almost every $x$.

\smallskip More generally, let $S\subseteq\mathbb N_{\geq1}$ and set
$a_n=\1_S(n)$ for $n\geq1$. Then
$A_N(r,y)=2r\,\#(S\cap[1,N])$.
If $\#(S\cap[1,N])=N^{\beta+o(1)}$ for some $0<\beta\leq1$,
the bounds in Assumption~\ref{ass:log-cumulative} follow
directly with $d=1$. Corollary~\ref{cor:log-cumulative-law}
therefore gives the hitting-time exponent $\frac{1}{\beta}$,
regardless of the spacing between successive accessible times.

\subsection{Delayed access to a target on the limiting attractor}
\label{subsec:delayed-access}

In the example of~\cite[Remark~24]{GalatoloFaranda2025},
slow convergence of the maps yields a lower bound of $2$
for the lower hitting-time exponent, while the limiting measure
has local dimension $1$ at the target. We show that the
hitting-time exponent exists and equals $2$.

\smallskip Let $X=\mathbb T\times\overline{\mathbb D}$ be the solid torus,
equipped with the maximum product metric, and let
$D(\theta)=2\theta\bmod 1$. For $n\geq0$ and  $(\theta,z)\in X$, define
\[
  F_n(\theta,z)=\bigl(D(\theta),(n+1)^{-1/2}\bigr)\ ,
\]
where the second coordinate lies on the real axis of the closed
unit disk. Let $\mu_0$ be the normalized Lebesgue product measure on
$X$, and let $m$ denote the normalized Lebesgue  measure on $\mathbb T$.
Since $D$ preserves $m$ and the second coordinate is deterministic, the distribution at each time $n\geq1$ is given by $\mu_n=m\otimes\delta_{n^{-1/2}}$.
These measures converge weakly to $\mu_\infty=m\otimes\delta_0$,
which has local dimension one at every point of
$\mathbb T\times\{0\}$.

Fix $y=(\theta_*,0)$ and $0<r<\frac{1}{2}$. The open ball $B_r(y)$ is
inaccessible as long as $n^{-1/2}\geq r$. Once $n^{-1/2}<r$,
its mass is exactly $2r$, so $\mu_n(B_r(y))=2r\, \1_{\{n>r^{-2}\}}$.  We have
\[
A_N(r,y)=2r\max\{N-\lfloor r^{-2}\rfloor,0\}\ ,\qquad 
N_r(y)=\lfloor r^{-2}\rfloor+\lceil(2r)^{-1}\rceil\sim r^{-2}\ .
\]
The first term counts the inaccessible iterates. The second
counts the additional iterates needed for the expected number
of visits to reach one.

To apply Theorem~\ref{thm:threshold-law}, first observe that for
every $0<u<2$ and all sufficiently small $r$,
\[
  A_{\lfloor r^{-(2-u)}\rfloor}(r,y)=0\ ,
  \qquad
  A_{\lfloor r^{-(2+u)}\rfloor}(r,y)\sim 2r^{-1-u}\ .
\]
Hence Assumption~\ref{ass:cumulative-threshold} holds with $h=2$.
The uniform correlation estimate~\eqref{eq:correlation} follows
from that of the doubling map. Indeed, for $1\leq j<k$, the two
observables on the base are the restrictions
$f(\,\cdot\,,j^{-1/2})$ and $g(\,\cdot\,,k^{-1/2})$, whose
Lipschitz norms are bounded by those of $f$ and $g$ on $X$.
For $j=0$, one averages $f$ over the initial disk coordinate, which
satisfies the same norm bound. The exponential correlation estimate
for $D$ therefore holds uniformly in $j$, as in
Section~\ref{subsec:square-times}. We conclude that
\[
  \lim_{r\to0}\frac{\log\tau_r(x,y)}{-\log r}=2\ ,
\]
for $\mu_0$-almost every $x$.

Both this example and the square-time example in
Section~\ref{subsec:square-times} have hitting-time exponent $2$.
There, only $\lfloor\sqrt N\rfloor$ of the first $N$ iterates
allow a visit. Here every iterate after the initial delay
assigns mass $2r$ to the ball. The delay of order $r^{-2}$
dominates the additional time of order $r^{-1}$.

\section{Lower bounds without mixing}
\label{sec:elementary-proof}

In this section we only assume the measurable sequential
setting of Section~\ref{subsec:exposure-setting}. We first observe that, in the proof of
Theorem~\ref{thm:cumulative-log-law}, decay of correlations
is only used to establish the upper bound on the hitting time.
Indeed, Steps~1 and~3 of the proof show that if there exists
a strictly decreasing sequence $r_k\to0$ with
$N_k=N_{r_k}(y)<\infty$ satisfying \textup{(E1)} and
\textup{(E2)}, then, for $\mu_0$-almost every $x$,
\begin{equation}\label{eq:no-mixing-lower-bound}
\liminf_{r\to0}
\frac{\log\tau_r(x,y)}{\log N_r(y)}
\geq1\ .
\end{equation}
A more elementary comparison can be obtained without any
admissibility assumption by considering the exposure times
$N_r(a,y)$ introduced in \eqref{eq:level-a-exposure-time}
at a summable sequence of vanishing levels.

\begin{proposition}[Comparison with cumulative-exposure times]
\label{thm:elementary-bound}
Let $(r_k)_{k\geq1}\subset\mathbb{R}^+$ be any sequence
with $r_k\to0$, and let $(\delta_k)_{k\geq1}$ be a sequence
of positive numbers such that
\begin{equation}\label{eq:summable-exposure-levels}
\sum_{k=1}^{\infty}\delta_k<\infty\ .
\end{equation}
Fix $y\in X$, set
$\mathcal N_k(y)=N_{r_k}(\delta_k,y)$,
and allow $\mathcal N_k(y)=+\infty$.
Then, for $\mu_0$-almost every $x\in X$,
\begin{equation}\label{eq:elementary-eventual-bound}
\tau_{r_k}(x,y)\geq\mathcal N_k(y)
\end{equation}
for all sufficiently large $k$,
where the inequality is understood in the extended real sense.
\end{proposition}

\begin{proof}

By the union bound and the definition of $\mathcal N_k(y)$,
\[
\mu_0\bigl(\tau_{r_k}(\cdot,y)<\mathcal N_k(y)\bigr)
\leq
\sum_{1\leq n<\mathcal N_k(y)}
\mu_n(B_{r_k}(y))
\leq\delta_k\ ,
\]
where the last inequality also holds when
$\mathcal N_k(y)=+\infty$ by monotone convergence.
The conclusion follows from
\eqref{eq:summable-exposure-levels} and the first
Borel--Cantelli lemma.
\end{proof}

\begin{remark}[Connection with the classical hitting-time indicators]
\label{rem:classical-indicators}

In the autonomous measure-preserving case, the preceding
proposition recovers the classical lower bounds for the
hitting-time indicators in terms of local dimensions
established in~\cite{Galatolo2005}.

Let $\mu$ be an invariant probability measure, take
$r_k=2^{-k}$, $\delta_k=k^{-2}$, and write
$m_k=\mu(B_{r_k}(y))$.
If all $m_k>0$, then
$\mathcal N_k(y)=\big\lceil \frac{k^{-2}}{m_k}\big\rceil$
and
$\log\mathcal N_k(y)=-\log m_k+O(\log k)$.
Taking logarithms in \eqref{eq:elementary-eventual-bound},
dividing by $k\log 2$ and using monotonicity between
consecutive dyadic radii, we obtain, for $\mu$-almost
every $x$,
\[
\liminf_{r\to0}\frac{\log\tau_r(x,y)}{-\log r}
\geq
\liminf_{r\to0}\frac{\log\mu(B_r(y))}{\log r}\ ,
\qquad
\limsup_{r\to0}\frac{\log\tau_r(x,y)}{-\log r}
\geq
\limsup_{r\to0}\frac{\log\mu(B_r(y))}{\log r}\ .
\]
If some $m_k=0$, invariance implies that almost every orbit
misses that ball at every iterate, and all four limits
above are $+\infty$.
\end{remark}

\end{document}